\documentclass[11pt,reqno]{amsart}

\usepackage[T1]{fontenc}

\usepackage{amsmath, amssymb, amsthm}
\allowdisplaybreaks[4]

\usepackage[mathscr]{eucal}

\usepackage{indentfirst}

\usepackage[pagebackref]{hyperref}
\hypersetup{colorlinks=true}

\numberwithin{equation}{section}
\theoremstyle{plain}
\newtheorem{theorem}{Theorem}[section]
\newtheorem{lemma}[theorem]{Lemma}
\newtheorem{corollary}[theorem]{Corollary}

\theoremstyle{definition}
\newtheorem{example}[theorem]{Example}

\newenvironment{kst}
{\setlength{\leftmargini}{2.4\parindent}%
	\begin{itemize}%
		\setlength{\itemsep}{-0.5mm}}%
	{\end{itemize}}

\begin{document}
\title[A bijective proof of an inequality for partitions with parts separated by parity]{A bijective proof of an inequality for partitions with parts separated by parity}

\author[H. Li]{Haijun Li
}
\address[Haijun Li]{College of Mathematics and Statistics, Chongqing University, Chongqing 401331, P.R. China}
\email{lihaijun@cqu.edu.cn; lihaijune@163.com}

\author[W. Qu]{Wenxia Qu}
\address[Wenxia Qu]{School of Mathematics and Statistics, Northwestern Polytechnical University, Xi'an 710072, P.R. China; MOE Key Laboratory for Complexity Science in Aerospace, Northwestern Polytechnical University, Xi'an 710072, P.R. China; Xi'an-Budapest Joint Research Center for Combinatorics, Northwestern Polytechnical University, Xi'an 710072, P.R. China}
\email{quwenxia0710@mail.nwpu.edu.cn}

\date{\today}

\begin{abstract}
Among the partitions of $n$ in which every odd part is greater than every even part, let $p_{eu}^{od}(n)$ and $p_{ed}^{ou}(n)$ count those with distinct odd parts and those with distinct even parts, respectively.
In this paper, we give a combinatorial proof of the inequality $p_{eu}^{od}(n)\le p_{ed}^{ou}(n)$ for every positive integer $n$ and show that equality holds if and only if $n=1$ or $4$.
By establishing twelve bijections and treating the remaining partitions separately, we construct an injection whose image contains at most two partitions with an even part.
As a consequence, we obtain $p_{eu}^{od}(n)\le o(n)+2$, where $o(n)$ denotes the number of partitions of $n$ into odd parts.
Equality in the latter inequality holds if and only if $n\in\{16,20,24\}$.
\end{abstract}


\maketitle
\section{Introduction}
Andrews~\cite{Andrews2019Partitions} introduced eight partition functions in his study of partitions with parts separated by parity.
These functions arise by specifying whether the odd parts are greater than or less than the even parts and whether the parts of each parity are distinct or unrestricted.
The study of such partitions goes back to~\cite{Andrews2018EvenParts}, where Andrews considered the partitions in which every even part is smaller than every odd part, defined the even-odd crank for these partitions and related them to the mock theta functions.
Bringmann and Jennings-Shaffer~\cite{Bringmann2019Note} gave further identities for the partition functions of~\cite{Andrews2019Partitions}. More recently, Keith and Sagan~\cite{Keith2026Partitions} developed a systematic bijective approach to partitions with parity restrictions, providing purely bijective proofs of several identities of Andrews~\cite{Andrews2018EvenParts,Andrews2019Partitions} and Bringmann and Jennings-Shaffer~\cite{Bringmann2019Note}.

For a positive integer $n$, consider the partitions of $n$ in which every odd part is greater than every even part.
Let $\mathcal{P}_{eu}^{od}(n)$ denote the set of such partitions in which the odd parts are distinct and the even parts are unrestricted.
Similarly, let $\mathcal{P}_{ed}^{ou}(n)$ denote the set of such partitions in which the even parts are distinct and the odd parts are unrestricted.
Throughout this paper, we adopt the convention of Ballantine and Welch~\cite{Ballantine2025Combinatorial}, referred to as Convention (BW) by Alanazi, Kalita, Mahanta and Saikia~\cite{Alanazi2026Inequalities}.
Thus we allow partitions consisting entirely of odd parts or entirely of even parts, subject to the above restrictions.
We also allow the part $1$.
For convenience, we write
\[
 \mathcal{A}(n)=\mathcal{P}_{eu}^{od}(n)\qquad\text{and}\qquad
 \mathcal{B}(n)=\mathcal{P}_{ed}^{ou}(n).
\]
Let $p_{eu}^{od}(n)=|\mathcal{A}(n)|$ and $p_{ed}^{ou}(n)=|\mathcal{B}(n)|$.

Bringmann, Craig and Nazaroglu~\cite[Section~5]{Bringmann2025On} obtained asymptotic formulas for these eight partition functions and asked for combinatorial proofs of the resulting inequalities.
In particular, for all sufficiently large $n$, we have
\[
 p_{od}^{eu}(n)<p_{eu}^{od}(n)<p_{ed}^{ou}(n),
\]
where $p_{od}^{eu}(n)$ counts partitions of $n$ into distinct odd parts and unrestricted even parts with every odd part less than every even part.
Comparisons of this kind between two classes of partitions of the same integer, distinguished by parity, are instances of the parity bias of partitions: Kim, Kim and Lovejoy~\cite{Kim2020ParityBias} compared the partitions of $n$ having more odd parts than even parts with those having more even parts than odd parts.

By constructing injections, Ballantine and Welch~\cite[Section~5]{Ballantine2025Combinatorial} gave combinatorial proofs of several of these inequalities.
They left three cases open, including the two inequalities displayed above.
Fan and Xia~\cite{Fan2026A} proved the first inequality for $n\ge50$.
The second inequality is the middle one in (1.8) of Alanazi, Kalita, Mahanta and Saikia~\cite{Alanazi2026Inequalities}, who also asked for a combinatorial proof in Section~10.
For these problems, conjugation provides a further combinatorial tool: using the conjugate partition together with a Franklin-type involution, Fu and Tang~\cite{Fu2025Conjugation} proved a parametrized identity that generalizes a bivariate generating function of Andrews, and obtained two families of congruences of Andrews--Beck type.
Generating functions and congruences for partitions with parity restrictions have likewise been obtained by MacMahon's partition analysis: Andrews and Paule~\cite{Andrews2025MPA} use the $\Omega$ operator together with the Radu--Ramanujan--Kolberg algorithm to treat, among other restrictions, the parity of the positions of the parts and the distinctness of the even parts or of the odd parts.

In this paper, we give a combinatorial proof of the following theorem.
\begin{theorem}\label{thm-main}
For every positive integer $n$,
\begin{equation}\label{eq-main-inequality}
 p_{eu}^{od}(n)\le p_{ed}^{ou}(n).
\end{equation}
Equality holds if and only if $n=1$ or $4$.
\end{theorem}

Let $\mathcal{O}(n)$ denote the set of partitions of $n$ into odd parts.
Since $\mathcal{O}(n)\subseteq\mathcal{B}(n)$, it is natural to ask whether there is an injection from $\mathcal{A}(n)$ to $\mathcal{O}(n)$.
However, for $n=16$, we have
\[
 |\mathcal{A}(16)|=34\qquad\text{and}\qquad |\mathcal{O}(16)|=32.
\]
Thus the image of any injection from $\mathcal{A}(16)$ to $\mathcal{B}(16)$ contains at least two partitions with an even part.
We shall construct an injection from $\mathcal{A}(n)$ to $\mathcal{B}(n)$ whose image contains at most two such partitions for each $n$.

We divide each of the sets $\mathcal{A}(n)$ and $\mathcal{B}(n)$ into thirteen pairwise disjoint subsets.
To this end, in Section~\ref{sec-preliminaries} we give a bijection for $\mathcal{A}(n)$ involving squares and a bijection for $\mathcal{O}(n)$ involving triangular numbers.
We use these two bijections in Section~\ref{sec-decompositions} to define the subsets $\mathcal{A}_i(n)$ and $\mathcal{B}_i(n)$, where $0\le i\le12$.

In Section~\ref{sec-bijections}, we establish a bijection between $\mathcal{A}_i(n)$ and $\mathcal{B}_i(n)$ for each $1\le i\le12$.
Since $\mathcal{B}_i(n)\subseteq\mathcal{O}(n)$ for $1\le i\le12$, only the partitions in $\mathcal{A}_0(n)$ can have images containing an even part.
In Section~\ref{sec-remaining-subsets}, we show that $|\mathcal{A}_0(n)|\le2$ and construct an injection from $\mathcal{A}_0(n)$ to $\mathcal{B}_0(n)$.
By considering the partitions in $\mathcal{B}_0(n)$ which are not in the image of this injection, we determine when equality holds in \eqref{eq-main-inequality}.

\section{Two preliminary bijections}\label{sec-preliminaries}
For a partition $\lambda=(\lambda_1,\ldots,\lambda_s)$, written in weakly decreasing order, let $|\lambda|$, $\ell(\lambda)$, $\lambda'$ and $m_a(\lambda)$ denote its weight, length, conjugate and multiplicity of $a$, respectively. We set $\lambda_i=0$ for $i>s$. Write $\lambda\cup\mu$ for multiset union and $\lambda\setminus\mu$ for removal of the indicated copies. The notation $a^k$ in a partition means $k$ copies of $a$. In particular, $(a^0)=\varnothing$.

\begin{lemma}\label{lem-square}
There is a bijection $\mathcal{F}$ from $\mathcal{A}(n)$ to the set of pairs $(b,\lambda)$ such that $b\ge0$ is an integer and $\lambda$ is a partition satisfying
\begin{equation}\label{eq-square-weight}
 n=b^2+2|\lambda|.
\end{equation}
\end{lemma}
\begin{proof}
Given $\pi\in\mathcal{A}(n)$, let $b$ be the number of its odd parts. Subtract the odd staircase $\delta_b=(2b-1,2b-3,\ldots,1)$ from the first $b$ parts and divide each resulting entry by $2$. That is, $\mathcal{F}(\pi)=(b,\lambda)$, where
\[
 \lambda_i=
 \begin{cases}
  (\pi_i-2b+2i-1)/2,&1\le i\le b,\\
  \pi_i/2,&i>b.
 \end{cases}
\]
We delete all zero parts. Since consecutive odd parts of $\pi$ differ by at least $2$ and $\pi_b-1\geq\pi_{b+1}$ for $b>0$, it follows that $\lambda$ is a well-defined partition. Moreover, by construction, we have
\[
|\lambda|=\frac{|\pi|-|\delta_b|}{2}.
\]
Since $|\delta_b|=b^2$, we obtain \eqref{eq-square-weight}.

Conversely, given $(b,\lambda)$, we set $\lambda_i=0$ for 
$i>\ell(\lambda)$ and define $\mathcal{F}^{-1}(b,\lambda)=\pi$, where
\begin{equation}\label{eq-square-inverse}
	\pi_i=
	\begin{cases}
		2\lambda_i+2b-2i+1, & 1\le i\le b,\\
		2\lambda_i, & i>b.
	\end{cases}
\end{equation}
In this definition, we delete all zero parts.
Since $\lambda$ is a partition, for $1\le i<b$, we have
\[
\pi_i-\pi_{i+1}=2(\lambda_i-\lambda_{i+1})+2\ge 2.
\]
Moreover, if $b>0$, then
\[
\pi_b=2\lambda_b+1>2\lambda_{b+1}=\pi_{b+1}.
\]
It follows that the odd parts of $\pi$ are distinct and each odd
part is greater than every even part. Since
\[
|\pi|=2|\lambda|+b^2=n,
\]
we deduce that $\pi\in\mathcal{A}(n)$.

It is straightforward to verify that
$\mathcal{F}^{-1}(\mathcal{F}(\pi))=\pi$ for any
$\pi\in\mathcal{A}(n)$ and
$\mathcal{F}(\mathcal{F}^{-1}(b,\lambda))=(b,\lambda)$
for any pair $(b,\lambda)$ satisfying \eqref{eq-square-weight}.
This completes the proof.
\end{proof}

Put $T_j=j(j+1)/2$. We next state another lemma that plays an important role in the proof of our main theorem. See Vandervelde~\cite[Proposition~1]{Vandervelde2010Balanced}.
\begin{lemma}\label{lem-triangular}
There is a bijection $\mathcal{G}$ from $\mathcal{O}(n)$ to the set of pairs $(j,\nu)$, where $j$ is a nonnegative integer and $\nu$ is a partition such that
\begin{equation}\label{eq-triangular-weight}
 n=T_j+2|\nu|.
\end{equation}
\end{lemma}
\begin{proof}
Given $\omega\in\mathcal{O}(n)$, we first apply Glaisher's bijection~\cite{Glaisher1883A} to obtain a partition $\mu$ of $n$ into distinct parts.
More precisely, for each odd integer $c$ with $m_c(\omega)>0$, we write $m_c(\omega)$ as a sum of distinct powers of $2$ and take one part $2^kc$ in $\mu$ for each summand $2^k$.

Let $E$ be the partition consisting of the even parts of $\mu$.
We write the odd parts of $\mu$ in two increasing lists
\[
 a_1<\cdots<a_u \qquad\text{and}\qquad c_1<\cdots<c_v,
\]
where $a_i\equiv1\pmod4$ and $c_i\equiv3\pmod4$. Either list may be empty.
We subtract the staircases $(1,5,\ldots,4u-3)$ and $(3,7,\ldots,4v-1)$ from the first and second lists, respectively, and divide each remaining entry by $4$.
Reading the resulting entries in reverse order, we obtain $\alpha$ and $\beta$, where
\begin{equation}\label{eq-staircases}
 \alpha_{u+1-i}=\frac{a_i-(4i-3)}{4}\quad(1\le i\le u),\qquad
 \beta_{v+1-i}=\frac{c_i-(4i-1)}{4}\quad(1\le i\le v).
\end{equation}
We delete all zero parts. Since consecutive terms in each list differ by at least $4$, we have $a_i\ge 4i-3$ for $1\le i\le u$ and $c_i\ge 4i-1$ for $1\le i\le v$.
It follows that $\alpha$ and $\beta$ are well-defined partitions with $\ell(\alpha)\le u$ and $\ell(\beta)\le v$.

Let $d=u-v$ and set
\begin{equation}\label{eq-triangular-index}
 j=\begin{cases}
  2d-1, & d>0,\\
  -2d, & d\le 0.
 \end{cases}
\end{equation}
Then $T_j=2d^2-d$. We construct the Ferrers diagram of a partition $\rho$ starting from a rectangle of $u$ rows and $v$ columns.
We adjoin the diagram of $\alpha$ to its right and that of $\beta'$ below it.
That is, we define
\begin{equation}\label{eq-rectangle}
 \rho=(v+\alpha_1,\ldots,v+\alpha_u,\beta'_1,\beta'_2,\ldots).
\end{equation}
Since $\beta'_1=\ell(\beta)\le v$, we deduce that $\rho$ is a well-defined partition. Here we allow $u=0$ or $v=0$.
We now define
\begin{equation}\label{eq-triangular-map}
 \mathcal{G}(\omega)=(j,\nu),\qquad \nu=\rho\cup\rho\cup(E/2),
\end{equation}
where $E/2$ is the partition obtained by dividing each part of $E$ by $2$.
By construction, $|\rho|=uv+|\alpha|+|\beta|$ and $2|\nu|=4|\rho|+|E|$. Hence
\begin{align*}
 |\omega|&=|E|+\sum_{i=1}^{u}(4i-3)+\sum_{i=1}^{v}(4i-1)+4(|\alpha|+|\beta|)\\
 &=|E|+2u^2-u+2v^2+v+4(|\alpha|+|\beta|)\\
 &=|E|+2d^2-d+4|\rho|\\
 &=T_j+2|\nu|.
\end{align*}
Thus we obtain \eqref{eq-triangular-weight}.

Conversely, given a pair $(j,\nu)$ satisfying 
\eqref{eq-triangular-weight}, we first construct two partitions 
$\rho$ and $E$ as follows.

For each positive integer $c$, write
\[
m_c(\nu)=2q_c+\epsilon_c,
\]
where $q_c$ is a nonnegative integer and $\epsilon_c\in\{0,1\}$.
We take $q_c$ copies of $c$ to form $\rho$. Moreover, if 
$\epsilon_c=1$, we take one copy of $2c$ to form $E$.
That is,
\[
m_c(\rho)=\left\lfloor\frac{m_c(\nu)}{2}\right\rfloor,
\qquad
m_{2c}(E)=m_c(\nu)-2m_c(\rho).
\]
Clearly, $E$ is a partition into distinct even parts and
\[
\nu=\rho\cup\rho\cup(E/2).
\]
Since the integers $q_c$ and $\epsilon_c$ are uniquely determined 
by $m_c(\nu)$, so are the partitions $\rho$ and $E$.

By \eqref{eq-triangular-index}, we have
\[
 d=\begin{cases}
 (j+1)/2, & \text{if $j$ is odd},\\
 -j/2, & \text{if $j$ is even}.
 \end{cases}
\]
To recover $u$ and $v$, we start with $(u,v)=(\max\{d,0\},\max\{-d,0\})$ and replace $(u,v)$ by $(u+1,v+1)$ as long as $\rho_{u+1}\ge v+1$.
Since $\rho$ has finitely many parts, this process terminates. The resulting pair satisfies
\[
 u-v=d,\qquad \rho_i\ge v\quad(1\le i\le u),\qquad \rho_{u+1}\le v.
\]
The dimensions of the rectangle in \eqref{eq-rectangle} satisfy the same conditions, which determine $u$ and $v$ uniquely. Indeed, if both $(u,v)$ and $(u+k,v+k)$ satisfied them for some $k\ge1$, then
\[
 v\ge\rho_{u+1}\ge\rho_{u+k}\ge v+k,
\]
a contradiction.

It now follows from \eqref{eq-rectangle} that
\[
 \alpha=(\rho_1-v,\ldots,\rho_u-v),\qquad
 \beta=(\rho_{u+1},\rho_{u+2},\ldots)'.
\]
We delete all zero parts. Clearly, $\ell(\alpha)\le u$ and $\ell(\beta)=\rho_{u+1}\le v$.
We now recover the two lists in \eqref{eq-staircases} by setting
\[
 a_i=4\alpha_{u+1-i}+4i-3\quad(1\le i\le u),\qquad
 c_i=4\beta_{v+1-i}+4i-1\quad(1\le i\le v).
\]
Since $\alpha$ and $\beta$ are partitions, consecutive terms in each list differ by at least $4$.
Moreover, $a_i\equiv1\pmod4$ and $c_i\equiv3\pmod4$.
Thus the parts in these two lists together with the parts of $E$ form a partition $\mu$ into distinct parts.

We define $\mathcal{G}^{-1}(j,\nu)=\omega$, where $\omega$ is obtained from $\mu$ by replacing each part $2^kc$, with $c$ odd, by $2^k$ copies of $c$.
Clearly, all parts of $\omega$ are odd. Since
\[
 |\omega|=|\mu|=|E|+4|\rho|+T_j=2|\nu|+T_j=n,
\]
we deduce that $\omega\in\mathcal{O}(n)$.

It is straightforward to verify that
$\mathcal{G}^{-1}(\mathcal{G}(\omega))=\omega$ for any $\omega\in\mathcal{O}(n)$ and
$\mathcal{G}(\mathcal{G}^{-1}(j,\nu))=(j,\nu)$ for any pair $(j,\nu)$ satisfying \eqref{eq-triangular-weight}.
This completes the proof.
\end{proof}

\begin{example}\label{exa-triangular}
Let $\omega=(13,11,5,3^3,1)\in\mathcal{O}(39)$.
Since $m_3(\omega)=3=2+1$ and all the other parts occur only once, Glaisher's bijection replaces two of the three copies of $3$ by a single $6$.
Thus $\mu=(13,11,6,5,3,1)$ and $E=(6)$.
The two increasing lists of odd parts are
\[
 (a_1,a_2,a_3)=(1,5,13)\qquad\text{and}\qquad (c_1,c_2)=(3,11).
\]
By \eqref{eq-staircases}, we have
\begin{align*}
 (\alpha_3,\alpha_2,\alpha_1)&=\tfrac14\bigl((1,5,13)-(1,5,9)\bigr)=(0,0,1),\\
 (\beta_2,\beta_1)&=\tfrac14\bigl((3,11)-(3,7)\bigr)=(0,1).
\end{align*}
Hence $\alpha=\beta=(1)$. Since $u=3$ and $v=2$, we have $d=3-2=1$ and $j=2d-1=1$.
We adjoin one cell to the right of the first row of the $3\times2$ rectangle and one cell below its first column.
By \eqref{eq-rectangle}, we obtain
\[
 \rho=(2+1,2+0,2+0,1)=(3,2,2,1).
\]
As $E/2=(3)$, it follows from \eqref{eq-triangular-map} that
\[
 \nu=(3,2,2,1)\cup(3,2,2,1)\cup(3)=(3^3,2^4,1^2).
\]
Thus $\mathcal{G}(\omega)=\bigl(1,(3^3,2^4,1^2)\bigr)$, and $T_1+2|\nu|=1+2\cdot19=39$.

Conversely, given $(j,\nu)=\bigl(1,(3^3,2^4,1^2)\bigr)$, we write
\[
 m_3(\nu)=3=2\cdot1+1,\qquad m_2(\nu)=4=2\cdot2+0,\qquad m_1(\nu)=2=2\cdot1+0.
\]
Thus $q_3=1$, $q_2=2$ and $q_1=1$, so we take one copy of $3$, two copies of $2$ and one copy of $1$ to form $\rho=(3,2,2,1)$.
Since $\epsilon_3=1$ and all the other $\epsilon_c$ are zero, we obtain $E=(2\cdot3)=(6)$.

Now $j=1$ gives $d=(j+1)/2=1$. Starting with $(u,v)=(1,0)$, we obtain $(2,1)$ since $\rho_2=2\ge1$, and then $(3,2)$ since $\rho_3=2\ge2$.
As $\rho_4=1<3$, we stop. Subtracting $2$ from each of the first three parts of $\rho$ gives $(1,0,0)$, so $\alpha=(1)$.
The remaining part of $\rho$ gives $\beta'=(1)$, whence $\beta=(1)$.
Restoring the two staircases gives
\begin{align*}
 (a_1,a_2,a_3)&=4(0,0,1)+(1,5,9)=(1,5,13),\\
 (c_1,c_2)&=4(0,1)+(3,7)=(3,11).
\end{align*}
Adjoining the part $6$ of $E$ gives $\mu=(13,11,6,5,3,1)$.
Splitting $6$ into two copies of $3$ and retaining the original $3$, we recover
\[
 \mathcal{G}^{-1}\bigl(1,(3^3,2^4,1^2)\bigr)=(13,11,5,3^3,1)=\omega.
\]
\end{example}

\section{Decompositions of the two sets}\label{sec-decompositions}
Let $n$ be a positive integer. We shall use the two bijections in Section~\ref{sec-preliminaries} to divide each of the sets $\mathcal{A}(n)$ and $\mathcal{B}(n)$ into thirteen pairwise disjoint subsets.
We denote these subsets by $\mathcal{A}_i(n)$ and $\mathcal{B}_i(n)$, respectively, where $0\le i\le12$.
For $1\le i\le12$, we shall establish a bijection between $\mathcal{A}_i(n)$ and $\mathcal{B}_i(n)$ in Section~\ref{sec-bijections}.

Given $\pi\in\mathcal{A}(n)$, let $\mathcal{F}(\pi)=(b,\lambda)$ be as in Lemma~\ref{lem-square}.
By Lemma~\ref{lem-triangular}, to construct a partition $\omega\in\mathcal{O}(n)$ from $\pi$, it suffices to find a nonnegative integer $j$ and a partition $\nu$ such that
\[
 b^2+2|\lambda|=T_j+2|\nu|.
\]
It follows that
\begin{equation}\label{eq-weight-difference}
 |\nu|-|\lambda|=\frac{b^2-T_j}{2}.
\end{equation}
In particular, $b$ and $T_j$ must have the same parity.
Since $T_j$ is even if and only if $j\equiv0,3\pmod4$, we first consider the permutation of the nonnegative integers which fixes $4r$ and $4r+1$ and interchanges $4r+2$ and $4r+3$ for each $r\ge0$.
Taking $j$ to be the image of $b$ under this permutation, we have
\[
 \frac{b^2-T_j}{2}=
 \begin{cases}
  4r^2-r,    & (b,j)=(4r,4r),\\
  4r^2+r,    & (b,j)=(4r+1,4r+1),\\
  4r^2+r-1,  & (b,j)=(4r+2,4r+3),\\
  4r^2+7r+3, & (b,j)=(4r+3,4r+2).
 \end{cases}
\]
For these choices of $j$, the right-hand side of \eqref{eq-weight-difference} is nonnegative unless $b=2$.
Thus, for $b\ne2$, we may obtain $\nu$ by adjoining $(b^2-T_j)/2$ ones to $\lambda$.

Suppose that $b=2$. Then $j=3$ gives $|\nu|=|\lambda|-1$.
If $\lambda$ contains a $1$, we obtain $\nu$ by deleting one copy of $1$ from $\lambda$.

We now consider the case where $b=2$ and $\lambda$ contains no ones.
Observe that for $b=j=4$, we have $(4^2-T_4)/2=3$.
Thus every partition $\nu$ obtained from a pair $(4,\lambda)$ by the above construction contains at least three ones.
We may therefore use the same index $j=4$ for $b=2$ if we can find a partition $\nu$ such that
\[
 m_1(\nu)\le2\qquad\text{and}\qquad |\nu|=|\lambda|+\frac{2^2-T_4}{2}=|\lambda|-3.
\]
These observations lead to the following decompositions.

\subsection{The decomposition of \texorpdfstring{$\mathcal{A}(n)$}{A(n)}}
Given $\pi\in\mathcal{A}(n)$, let $b$ be the number of odd parts of $\pi$ and let $\mathcal{F}(\pi)=(b,\lambda)$.
Throughout this section, $r$ and $k$ denote nonnegative integers. For a partition $\lambda$, we write $c\in\lambda$ if $c$ is a part of $\lambda$.
We first define the following five subsets of $\mathcal{A}(n)$ according to the value of $b$.
\begin{kst}
\item[(1)] $\mathcal{A}_1(n)=\{\pi\in\mathcal{A}(n)\mid b=4r,\ r\ne1\}$.
\item[(2)] $\mathcal{A}_2(n)=\{\pi\in\mathcal{A}(n)\mid b=4r+1\}$.
\item[(3)] $\mathcal{A}_3(n)=\{\pi\in\mathcal{A}(n)\mid b=4r+2,\ r\ge1\}$.
\item[(4)] $\mathcal{A}_4(n)=\{\pi\in\mathcal{A}(n)\mid b=4r+3\}$.
\item[(5)] $\mathcal{A}_5(n)=\{\pi\in\mathcal{A}(n)\mid b=4\}$.
\end{kst}

Suppose that $b=2$. If $1\notin\lambda$ and $3\in\lambda$, deleting one copy of $3$ decreases the weight of $\lambda$ by $3$.
If neither $1$ nor $3$ occurs in $\lambda$ but $4\in\lambda$, we may replace one copy of $4$ by a $1$.
Accordingly, we define
\begin{kst}
\item[(6)] $\mathcal{A}_6(n)=\{\pi\in\mathcal{A}(n)\mid b=2,\ 1\in\lambda\}$.
\item[(7)] $\mathcal{A}_7(n)=\{\pi\in\mathcal{A}(n)\mid b=2,\ 1\notin\lambda,\ 3\in\lambda\}$.
\item[(8)] $\mathcal{A}_8(n)=\{\pi\in\mathcal{A}(n)\mid b=2,\ 1,3\notin\lambda,\ 4\in\lambda\}$.
\end{kst}

It remains to consider those $\pi$ for which $b=2$ and $\lambda$ contains none of the parts $1$, $3$ and $4$.
Let $k=m_2(\lambda)$ and let $\ell$ be the number of parts of $\lambda$ greater than $2$, counted with multiplicity.
We write
\begin{equation}\label{eq-lambda}
 \lambda=(v_1,\ldots,v_\ell,2^k),\qquad v_1\ge\cdots\ge v_\ell\ge5,
\end{equation}
where we understand that $\lambda=(2^k)$ if $\ell=0$.
According to the number and sizes of the parts of $\lambda$ greater than $2$, we define
\begin{kst}
\item[(9)] $\mathcal{A}_9(n)=\{\pi\in\mathcal{A}(n)\mid b=2,\ \lambda=(v_1,\ldots,v_\ell,2^k),\ \ell\ge3,\ v_\ell\ge5\}$.
\item[(10)] $\mathcal{A}_{10}(n)=\{\pi\in\mathcal{A}(n)\mid b=2,\ \lambda=(v_1,v_2,2^k),\ v_1>v_2\ge5\}$.
\item[(11)] $\mathcal{A}_{11}(n)=\{\pi\in\mathcal{A}(n)\mid b=2,\ \lambda=(w,w,2^k),\ w\ge5\}$.
\item[(12)] $\mathcal{A}_{12}(n)=\{\pi\in\mathcal{A}(n)\mid b=2,\ \lambda=(w,2^k),\ w\ge8\}$.
\end{kst}

Finally, let $\mathcal{A}_0(n)$ be the set of all $\pi\in\mathcal{A}(n)$ such that $b=2$ and
\begin{equation}\label{eq-exceptional-partitions}
 \lambda\in\{(2^k),(5,2^k),(6,2^k),(7,2^k)\}
 \quad\text{for some } k\ge0.
\end{equation}

We now show that each partition $\pi\in\mathcal{A}(n)$ belongs to exactly one of the above subsets.
If $b\notin\{2,4\}$, then the residue of $b$ modulo $4$ determines a unique $i$, $1\le i\le4$, such that $\pi\in\mathcal{A}_i(n)$.
If $b=4$, then $\pi\in\mathcal{A}_5(n)$.

Now let $b=2$.
If $\lambda$ contains at least one of $1$, $3$ and $4$, let $c$ be the least of these integers occurring in $\lambda$.
Then $\pi$ belongs to $\mathcal{A}_6(n)$, $\mathcal{A}_7(n)$ or $\mathcal{A}_8(n)$ according as $c=1$, $3$ or $4$.

Otherwise, $\lambda$ is of the form \eqref{eq-lambda}.
If $\ell\ge3$, then $\pi\in\mathcal{A}_9(n)$.
For $\ell=2$, the two largest parts of $\lambda$ are either distinct or equal, giving $\mathcal{A}_{10}(n)$ and $\mathcal{A}_{11}(n)$, respectively.
If $\ell=1$ and $v_1\ge8$, then $\pi\in\mathcal{A}_{12}(n)$.
The only remaining possibilities are $\ell=0$ or $\ell=1$ with $5\le v_1\le7$, which give precisely the four forms in \eqref{eq-exceptional-partitions}.
It follows that the thirteen subsets are pairwise disjoint and their union is $\mathcal{A}(n)$. That is,
\begin{equation}\label{eq-decomposition-a}
 \mathcal{A}_i(n)\cap\mathcal{A}_{i'}(n)=\varnothing
 \quad(0\le i<i'\le12),\qquad
 \bigcup_{i=0}^{12}\mathcal{A}_i(n)=\mathcal{A}(n).
\end{equation}

\subsection{The decomposition of \texorpdfstring{$\mathcal{B}(n)$}{B(n)}}
Recall that $\mathcal{O}(n)$ is the set of all partitions of $n$ into odd parts and that $\mathcal{O}(n)\subseteq\mathcal{B}(n)$.
Given $\omega\in\mathcal{O}(n)$, let $\mathcal{G}(\omega)=(j,\nu)$ and set $m=m_1(\nu)$ and $t=m_2(\nu)$.
Let $h$ be the number of parts of $\nu$ greater than $2$, counted with multiplicity.
We write
\begin{equation}\label{eq-nu}
 \nu=(x_1,\ldots,x_h,2^t,1^m),\qquad x_1\ge\cdots\ge x_h\ge3.
\end{equation}
If $h=0$, then $\nu=(2^t,1^m)$.

We first define four subsets of $\mathcal{O}(n)$ corresponding to $\mathcal{A}_1(n),\ldots,\mathcal{A}_4(n)$.
In each case the lower bound on $m$ is the number of ones adjoined to $\lambda$ as determined by \eqref{eq-weight-difference}.
\begin{kst}
\item[(1)] $\mathcal{B}_1(n)=\{\omega\in\mathcal{O}(n)\mid j=4r,\ r\ne1,\ m\ge4r^2-r\}$.
\item[(2)] $\mathcal{B}_2(n)=\{\omega\in\mathcal{O}(n)\mid j=4r+1,\ m\ge4r^2+r\}$.
\item[(3)] $\mathcal{B}_3(n)=\{\omega\in\mathcal{O}(n)\mid j=4r+3,\ r\ge1,\ m\ge4r^2+r-1\}$.
\item[(4)] $\mathcal{B}_4(n)=\{\omega\in\mathcal{O}(n)\mid j=4r+2,\ m\ge4r^2+7r+3\}$.
\end{kst}

For $b=4$, we have $j=4$ and adjoin three ones to $\lambda$.
For $b=2$ and $1\in\lambda$, we have $j=3$ and delete one copy of $1$ from $\lambda$.
In the latter case there is no restriction on the number of ones in $\nu$.
Accordingly, we define
\begin{kst}
\item[(5)] $\mathcal{B}_5(n)=\{\omega\in\mathcal{O}(n)\mid j=4,\ m\ge3\}$.
\item[(6)] $\mathcal{B}_6(n)=\{\omega\in\mathcal{O}(n)\mid j=3\}$.
\end{kst}

It remains to define six subsets for which $j=4$ and $m\le2$.
Deleting a $3$ in the case of $\mathcal{A}_7(n)$ gives $m=0$, while replacing a $4$ by a $1$ in the case of $\mathcal{A}_8(n)$ gives $m=1$ and $3\notin\nu$.
We define
\begin{kst}
\item[(7)] $\mathcal{B}_7(n)=\{\omega\in\mathcal{O}(n)\mid j=4,\ m=0\}$.
\item[(8)] $\mathcal{B}_8(n)=\{\omega\in\mathcal{O}(n)\mid j=4,\ m=1,\ 3\notin\nu\}$.
\item[(9)] $\mathcal{B}_9(n)=\{\omega\in\mathcal{O}(n)\mid j=4,\ m=2,\ h\ge3,\ x_1-x_2\ge2h-5\}$.
\item[(10)] $\mathcal{B}_{10}(n)=\{\omega\in\mathcal{O}(n)\mid j=4,\ m=2,\ h=2\}$.
\item[(11)] $\mathcal{B}_{11}(n)=\{\omega\in\mathcal{O}(n)\mid j=4,\ m=1,\ h=2,\ x_2=3,\ x_1\text{ odd}\}$.
\item[(12)] $\mathcal{B}_{12}(n)=\{\omega\in\mathcal{O}(n)\mid j=4,\ m=2,\ h=1\}$.
\end{kst}
Finally, let
\[
 \mathcal{B}_0(n)=\mathcal{B}(n)\setminus\bigcup_{i=1}^{12}\mathcal{B}_i(n).
\]

We now show that $\mathcal{B}_1(n),\ldots,\mathcal{B}_{12}(n)$ are pairwise disjoint.
For $j\notin\{3,4\}$, at most one of the first four conditions holds, since the corresponding residues of $j$ modulo $4$ are distinct.
For $j=3$, only $\mathcal{B}_6(n)$ contains $\omega$.

Suppose that $j=4$. The cases $m\ge3$ and $m=0$ give $\mathcal{B}_5(n)$ and $\mathcal{B}_7(n)$, respectively.
If $m=1$, then $\mathcal{B}_8(n)$ and $\mathcal{B}_{11}(n)$ are disjoint, since the former requires $3\notin\nu$ and the latter requires $x_2=3$.
If $m=2$, the conditions $h\ge3$, $h=2$ and $h=1$ distinguish $\mathcal{B}_9(n)$, $\mathcal{B}_{10}(n)$ and $\mathcal{B}_{12}(n)$, respectively.
Thus the twelve subsets are pairwise disjoint. By the definition of $\mathcal{B}_0(n)$, we obtain
\begin{equation}\label{eq-decomposition-b}
 \mathcal{B}_i(n)\cap\mathcal{B}_{i'}(n)=\varnothing
 \quad(0\le i<i'\le12),\qquad
 \bigcup_{i=0}^{12}\mathcal{B}_i(n)=\mathcal{B}(n).
\end{equation}

Besides all partitions in $\mathcal{B}(n)$ having an even part, $\mathcal{B}_0(n)$ may also contain partitions into odd parts.
For instance, let $\omega=(11,3)$. In Lemma~\ref{lem-triangular}, we have $E=\varnothing$ and $(u,v)=(0,2)$.
Since $(3,11)-(3,7)=(0,4)$, we obtain $\beta=(1)$ and $\rho=\beta'=(1)$.
Thus $\mathcal{G}(\omega)=(4,(1^2))$. As $m=2$ and $h=0$, we deduce that $\omega\in\mathcal{B}_0(14)$.

\section{Twelve bijections}\label{sec-bijections}
In this section, we shall establish a bijection $\phi_i$ between $\mathcal{A}_i(n)$ and $\mathcal{B}_i(n)$ for each $1\le i\le12$.
Given $\pi\in\mathcal{A}_i(n)$, let $\mathcal{F}(\pi)=(b,\lambda)$ be as in Lemma~\ref{lem-square}.
We first construct a pair $(j,\nu)=f_i(b,\lambda)$ satisfying \eqref{eq-weight-difference}.
Since
\[
 T_j+2|\nu|=b^2+2|\lambda|=n,
\]
it follows from Lemma~\ref{lem-triangular} that $\omega=\mathcal{G}^{-1}(j,\nu)$ is a partition of $n$ into odd parts.
We define $\phi_i(\pi)=\omega$ and verify in each case that $\omega\in\mathcal{B}_i(n)$.

Conversely, given $\omega\in\mathcal{B}_i(n)$, we first apply Lemma~\ref{lem-triangular} to obtain $\mathcal{G}(\omega)=(j,\nu)$.
We then determine both $b$ and $\lambda$ from $j$ and $\nu$ and recover $\pi$ by \eqref{eq-square-inverse}.
That is,
\begin{align}
 \phi_i&=\mathcal{G}^{-1}\circ f_i\circ\mathcal{F},\nonumber\\
 \phi_i^{-1}&=\mathcal{F}^{-1}\circ f_i^{-1}\circ\mathcal{G}.\label{eq-composition}
\end{align}
Since $\mathcal{F}$ and $\mathcal{G}$ are bijections, it suffices to show that $f_i$ and $f_i^{-1}$ are well defined and are inverses of each other.

We first consider the case $b\notin\{2,4\}$.
For convenience, let
\begin{align*}
 e_1&=4r^2-r,   & e_2&=4r^2+r,\\
 e_3&=4r^2+r-1, & e_4&=4r^2+7r+3.
\end{align*}
As shown in Section~\ref{sec-decompositions}, the number of ones to be adjoined to $\lambda$ is $e_i$ for $\pi\in\mathcal{A}_i(n)$, $1\le i\le4$.
In particular, $e_3\ge0$ since $r\ge1$ in the definition of $\mathcal{A}_3(n)$.

\begin{lemma}\label{lem-bijection-1}
There is a bijection $\phi_{1}$ between $\mathcal{A}_{1}(n)$ and $\mathcal{B}_{1}(n)$.
\end{lemma}
\begin{proof}
Given $\pi\in\mathcal{A}_1(n)$, let $\mathcal{F}(\pi)=(b,\lambda)$.
By the definition of $\mathcal{A}_1(n)$, we have $b=4r$ for some nonnegative integer $r\ne1$.
We set $j=b$ and adjoin $e_1$ ones to $\lambda$ to form $\nu$. That is,
\[
 f_1(4r,\lambda)=\bigl(4r,\lambda\cup(1^{e_1})\bigr).
\]
Since
\[
 |\nu|-|\lambda|=e_1=4r^2-r=\frac{(4r)^2-T_{4r}}{2},
\]
we obtain \eqref{eq-weight-difference}. Moreover, $m_1(\nu)=m_1(\lambda)+e_1\ge e_1$.
Thus $\mathcal{G}^{-1}(j,\nu)\in\mathcal{B}_1(n)$.

Conversely, given $\omega\in\mathcal{B}_1(n)$, let $\mathcal{G}(\omega)=(j,\nu)$.
Then $r=j/4$ is a nonnegative integer different from $1$.
Since $\nu$ contains at least $e_1$ ones, we may delete $e_1$ of them and set
\[
 f_1^{-1}(j,\nu)=\bigl(j,\nu\setminus(1^{e_1})\bigr).
\]
The resulting pair has $b=j=4r$, so \eqref{eq-square-inverse} gives a partition in $\mathcal{A}_1(n)$.
When $r=0$, we have $e_1=0$ and $\lambda=\nu$.
Since the two operations on the ones are mutually inverse, it follows from \eqref{eq-composition} that
\[
 \phi_1^{-1}(\phi_1(\pi))=\pi\qquad\text{and}\qquad
 \phi_1(\phi_1^{-1}(\omega))=\omega.
\]
This completes the proof.
\end{proof}

For instance, take $\pi=(17,15,11,9,7,5,3,1)\in\mathcal{A}_1(68)$.
The subtraction in Lemma~\ref{lem-square} gives
\[
 (17,15,11,9,7,5,3,1)-(15,13,11,9,7,5,3,1)=(2,2,0,0,0,0,0,0).
\]
Halving the two positive entries yields $(b,\lambda)=(8,(1^2))$.
Since $r=2$, the map $f_1$ adjoins $4\cdot2^2-2=14$ ones to $\lambda$, so that $(j,\nu)=(8,(1^{16}))$.
In Lemma~\ref{lem-triangular}, $m_1(\nu)=16=2\cdot8$ gives $\rho=(1^8)$ and $E=\varnothing$.
Since $d=-4$ and $\rho_1=1<5$, we have $(u,v)=(0,4)$ and $\beta=\rho'=(8)$.
Restoring the second staircase gives
\[
 4(0,0,0,8)+(3,7,11,15)=(3,7,11,47).
\]
Thus $\omega=\phi_1(\pi)=(47,11,7,3)\in\mathcal{B}_1(68)$.
Conversely, the four parts of $\omega$ are all congruent to $3$ modulo $4$, so $j=8$.
Subtracting $(3,7,11,15)$ from $(3,7,11,47)$ and dividing by $4$ recovers $\beta=(8)$ and hence $\nu=(1^{16})$.
We delete fourteen ones to obtain $\lambda=(1^2)$. Since $b=8$, adding $2$ to each of the first two parts of $\delta_8$ gives back $\pi$.

\begin{lemma}\label{lem-bijection-2}
There is a bijection $\phi_{2}$ between $\mathcal{A}_{2}(n)$ and $\mathcal{B}_{2}(n)$.
\end{lemma}
\begin{proof}
Let $\pi\in\mathcal{A}_2(n)$ and $\mathcal{F}(\pi)=(4r+1,\lambda)$.
Since
\[
 \frac{(4r+1)^2-T_{4r+1}}{2}=4r^2+r=e_2,
\]
we keep the index $4r+1$ and adjoin $e_2$ ones to $\lambda$.
More precisely, we define
\[
 f_2(4r+1,\lambda)=\bigl(4r+1,\lambda\cup(1^{e_2})\bigr).
\]
Then $j=4r+1$, $|\nu|=|\lambda|+e_2$ and $m_1(\nu)\ge e_2$.
Hence $\phi_2(\pi)\in\mathcal{B}_2(n)$.

Conversely, suppose that $\omega\in\mathcal{B}_2(n)$ and $\mathcal{G}(\omega)=(j,\nu)$.
We have $r=(j-1)/4$ and $m_1(\nu)\ge4r^2+r$.
Deleting exactly $4r^2+r$ ones from $\nu$, we obtain
\[
 f_2^{-1}(j,\nu)=\bigl(j,\nu\setminus(1^{e_2})\bigr).
\]
Since $b=j=4r+1$, the partition $\mathcal{F}^{-1}(b,\lambda)$ belongs to $\mathcal{A}_2(n)$.
Adjoining $e_2$ ones to $\nu\setminus(1^{e_2})$ recovers $\nu$, and deleting $e_2$ ones from $\lambda\cup(1^{e_2})$ recovers $\lambda$.
Hence $\phi_2$ is a bijection.
\end{proof}

For $\pi=(11,9,5,3,1)\in\mathcal{A}_2(29)$, subtracting $\delta_5=(9,7,5,3,1)$ leaves $(2,2,0,0,0)$.
Hence $(b,\lambda)=(5,(1^2))$ by Lemma~\ref{lem-square}.
Here $r=1$, so $f_2$ adjoins five ones and gives $(j,\nu)=(5,(1^7))$.
Since $7=2\cdot3+1$, Lemma~\ref{lem-triangular} gives $\rho=(1^3)$ and $E=(2)$.
Now $d=3$ and $\rho_4=0$, so $(u,v)=(3,0)$ and $\alpha=(1^3)$.
Adding $4$ to each part of $(1,5,9)$ gives $(5,9,13)$. Splitting $2$ into two ones, we obtain $\omega=\phi_2(\pi)=(13,9,5,1^2)\in\mathcal{B}_2(29)$.
In the reverse direction, combining the two ones recovers $E=(2)$, leaving the three parts $5$, $9$ and $13$.
These give $j=5$ and $\rho=(1^3)$, whence $\nu=(1^7)$.
Deleting five of the seven ones gives $(b,\lambda)=(5,(1^2))$.
Adding $2$ to the first two parts of $\delta_5$ recovers $\pi$.

\begin{lemma}\label{lem-bijection-3}
There is a bijection $\phi_{3}$ between $\mathcal{A}_{3}(n)$ and $\mathcal{B}_{3}(n)$.
\end{lemma}
\begin{proof}
Given $\pi\in\mathcal{A}_3(n)$, we have $\mathcal{F}(\pi)=(4r+2,\lambda)$ for some $r\ge1$.
In this case we increase $b$ by $1$ and take $j=4r+3$.
By \eqref{eq-weight-difference}, the number of ones to be adjoined is
\[
 \frac{(4r+2)^2-T_{4r+3}}{2}=4r^2+r-1=e_3.
\]
We therefore define
\[
 f_3(4r+2,\lambda)=\bigl(4r+3,\lambda\cup(1^{e_3})\bigr).
\]
Since $j=4r+3\ge7$ and $m_1(\nu)\ge e_3$, we deduce that $\phi_3(\pi)\in\mathcal{B}_3(n)$.

Conversely, given $\omega\in\mathcal{B}_3(n)$, let $\mathcal{G}(\omega)=(j,\nu)$.
Then $r=(j-3)/4\ge1$ and $\nu$ contains at least $e_3$ ones.
We decrease $j$ by $1$ and delete $e_3$ ones from $\nu$. That is,
\[
 f_3^{-1}(j,\nu)=\bigl(j-1,\nu\setminus(1^{e_3})\bigr).
\]
Thus $b=j-1=4r+2$ and $\mathcal{F}^{-1}(b,\lambda)\in\mathcal{A}_3(n)$.
Since $(j-3)/4=(b-2)/4$, the same value of $r$ is obtained in both constructions.
Hence $f_3$ and $f_3^{-1}$ are inverses of each other.
\end{proof}

To illustrate the change of index, consider $\pi=(13,11,7,5,3,1)\in\mathcal{A}_3(40)$.
Only the first two parts exceed the corresponding parts of $\delta_6$, each by $2$. Thus Lemma~\ref{lem-square} gives $(b,\lambda)=(6,(1^2))$.
Here $f_3$ raises the index to $7$. Since $6^2-T_7=8$, we must adjoin four ones, whence $(j,\nu)=(7,(1^6))$.
By Lemma~\ref{lem-triangular}, $6=2\cdot3$ gives $\rho=(1^3)$ and $E=\varnothing$.
Since $d=(7+1)/2=4$ and $\rho_5=0$, we have $(u,v)=(4,0)$.
Taking $\alpha_4=0$ in \eqref{eq-staircases}, we obtain
\[
 (1,5,9,13)+4(0,1,1,1)=(1,9,13,17).
\]
In decreasing order, these parts give $\omega=\phi_3(\pi)=(17,13,9,1)\in\mathcal{B}_3(40)$.
The four parts of $\omega$ are congruent to $1$ modulo $4$, which gives $j=2\cdot4-1=7$.
The differences $0,4,4,4$ from the staircase give $\rho=(1^3)$, so $\nu=(1^6)$.
The map $f_3^{-1}$ recovers $b=7-1=6$ and leaves two ones in $\lambda$.
By \eqref{eq-square-inverse}, the first two parts of $\delta_6$ increase by $2$, giving back $\pi$.

\begin{lemma}\label{lem-bijection-4}
There is a bijection $\phi_{4}$ between $\mathcal{A}_{4}(n)$ and $\mathcal{B}_{4}(n)$.
\end{lemma}
\begin{proof}
Suppose that $\pi\in\mathcal{A}_4(n)$ and $\mathcal{F}(\pi)=(4r+3,\lambda)$.
We decrease the index by $1$, so that $j=4r+2$. Since
\[
 (4r+3)^2-T_{4r+2}=2(4r^2+7r+3)=2e_4,
\]
we adjoin $e_4$ ones to $\lambda$ and define
\[
 f_4(4r+3,\lambda)=\bigl(4r+2,\lambda\cup(1^{e_4})\bigr).
\]
It follows that \eqref{eq-weight-difference} holds and $m_1(\nu)\ge e_4$.
Consequently, $\phi_4(\pi)\in\mathcal{B}_4(n)$.

Conversely, let $\omega\in\mathcal{B}_4(n)$ and $\mathcal{G}(\omega)=(j,\nu)$.
The integer $r=(j-2)/4$ determines $e_4$, and the condition $m_1(\nu)\ge e_4$ allows us to delete $e_4$ ones.
We set
\[
 f_4^{-1}(j,\nu)=\bigl(j+1,\nu\setminus(1^{e_4})\bigr).
\]
This gives $b=j+1=4r+3$ and hence a partition in $\mathcal{A}_4(n)$.
Increasing the index by $1$ and deleting the $e_4$ ones reverse the two operations defining $f_4$, as desired.
\end{proof}

The smallest possible index in this case is $b=3$. Take, for example, $\pi=(7,5,1)\in\mathcal{A}_4(13)$.
Subtracting $(5,3,1)$ leaves $(2,2,0)$, so $(b,\lambda)=(3,(1^2))$ by Lemma~\ref{lem-square}.
For $r=0$, the map $f_4$ lowers the index by one and adjoins three ones, giving $(j,\nu)=(2,(1^5))$.
In the notation of Lemma~\ref{lem-triangular}, $5=2\cdot2+1$ gives $\rho=(1^2)$ and $E=(2)$.
Here $d=-1$ and $\rho_1<2$, so $(u,v)=(0,1)$ and $\beta=\rho'=(2)$.
Thus the second list consists of the single part $3+4\cdot2=11$.
Splitting $2$ into two ones yields $\omega=\phi_4(\pi)=(11,1^2)\in\mathcal{B}_4(13)$.
Conversely, the part $11$ gives $\beta_1=(11-3)/4=2$, and the two ones give $E=(2)$.
Hence $\mathcal{G}(\omega)=(2,(1^5))$. Increasing the index by $1$ and deleting three ones gives $(b,\lambda)=(3,(1^2))$, whence $\pi=(5+2,3+2,1)=(7,5,1)$.

We now turn to the cases $b=4$ and $b=2$.
In both cases we shall use the index $j=4$.
When $j=4$, the multiplicity of $1$ in $\nu$ will enable us to distinguish the images of the partitions with $b=4$ from those with $b=2$.

\begin{lemma}\label{lem-bijection-5}
There is a bijection $\phi_{5}$ between $\mathcal{A}_{5}(n)$ and $\mathcal{B}_{5}(n)$.
\end{lemma}
\begin{proof}
Given $\pi\in\mathcal{A}_5(n)$, let $\mathcal{F}(\pi)=(4,\lambda)$.
Since $4^2-T_4=16-10=6$, we take $j=4$ and adjoin three ones to $\lambda$.
That is,
\[
 f_5(4,\lambda)=\bigl(4,\lambda\cup(1^3)\bigr).
\]
Thus $|\nu|=|\lambda|+3$ and $m_1(\nu)=m_1(\lambda)+3\ge3$.
It follows that $\mathcal{G}^{-1}(4,\nu)\in\mathcal{B}_5(n)$.

Conversely, given $\omega\in\mathcal{B}_5(n)$, we have $\mathcal{G}(\omega)=(4,\nu)$, where $m_1(\nu)\ge3$.
We set $b=4$ and delete exactly three ones from $\nu$. More precisely,
\[
 f_5^{-1}(4,\nu)=\bigl(4,\nu\setminus(1^3)\bigr).
\]
The remaining ones, if any, are parts of $\lambda$.
Since $\mathcal{A}_5(n)$ imposes no restriction on $m_1(\lambda)$, this gives a partition in $\mathcal{A}_5(n)$.
Adjoining the three deleted ones recovers $\nu$, which completes the proof.
\end{proof}

The same partition $\nu=(1^5)$ occurs when $\pi=(9,7,3,1)\in\mathcal{A}_5(20)$.
Indeed, subtracting $(7,5,3,1)$ and dividing by $2$ gives $(b,\lambda)=(4,(1^2))$ by Lemma~\ref{lem-square}.
The map $f_5$ adjoins three ones and leaves the index unchanged, so $(j,\nu)=(4,(1^5))$.
As in the preceding example, $\rho=(1^2)$ and $E=(2)$.
This time $j=4$ gives $d=-2$, so the rectangle in Lemma~\ref{lem-triangular} has dimensions $(0,2)$.
With $\beta=(2)$, we obtain
\[
 4(0,2)+(3,7)=(3,15).
\]
Splitting the part $2$ of $E$ into two ones gives $\omega=\phi_5(\pi)=(15,3,1^2)\in\mathcal{B}_5(20)$.

Conversely, combining the two ones in $\omega$ gives $E=(2)$.
The remaining parts $3$ and $15$ give $d=-2$ and $\beta=(2)$, since $(15-7)/4=2$.
Thus $j=4$, $\rho=\beta'=(1^2)$ and
\[
 \nu=(1^2)\cup(1^2)\cup(1)=(1^5).
\]
Since $m=5\ge3$, we take $b=4$ and delete three ones to obtain $\lambda=(1^2)$.
By \eqref{eq-square-inverse}, we recover
\[
 2(1,1,0,0)+(7,5,3,1)=(9,7,3,1)=\pi.
\]

\begin{lemma}\label{lem-bijection-6}
There is a bijection $\phi_{6}$ between $\mathcal{A}_{6}(n)$ and $\mathcal{B}_{6}(n)$.
\end{lemma}
\begin{proof}
Let $\pi\in\mathcal{A}_6(n)$ and $\mathcal{F}(\pi)=(2,\lambda)$.
By the definition of $\mathcal{A}_6(n)$, we have $1\in\lambda$.
We delete one copy of $1$ from $\lambda$ and define
\[
 f_6(2,\lambda)=\bigl(3,\lambda\setminus(1)\bigr).
\]
Since $|\nu|=|\lambda|-1$, we have
\[
 T_3+2|\nu|=6+2(|\lambda|-1)=2^2+2|\lambda|=n.
\]
Thus $\omega=\mathcal{G}^{-1}(3,\nu)$ belongs to $\mathcal{B}_6(n)$.

Conversely, let $\omega\in\mathcal{B}_6(n)$. Then $\mathcal{G}(\omega)=(3,\nu)$.
We adjoin a $1$ to $\nu$ and set
\[
 f_6^{-1}(3,\nu)=\bigl(2,\nu\cup(1)\bigr).
\]
Clearly, $b=2$ and $1\in\lambda$, even when $\nu$ is empty.
Hence $\mathcal{F}^{-1}(2,\lambda)\in\mathcal{A}_6(n)$.
Deleting one copy of $1$ from $\nu\cup(1)$ gives back $\nu$, and adjoining a $1$ to $\lambda\setminus(1)$ gives back $\lambda$.
This proves that $\phi_6$ is a bijection.
\end{proof}

For $\pi=(5,3)\in\mathcal{A}_6(8)$, we have $(5,3)-(3,1)=(2,2)$, whence $(b,\lambda)=(2,(1^2))$ by Lemma~\ref{lem-square}.
The map $f_6$ removes one of the two ones and raises the index to $3$, leaving $(j,\nu)=(3,(1))$.
In Lemma~\ref{lem-triangular}, the single $1$ gives $E=(2)$ and $\rho=\varnothing$. Since $d=2$, we have $(u,v)=(2,0)$.
The staircase $(1,5)$ already contains a $1$, and splitting $2$ supplies two more. This accounts for all three ones in $\omega=\phi_6(\pi)=(5,1^3)\in\mathcal{B}_6(8)$.
Conversely, writing $3=2+1$ for the multiplicity of $1$ in $\omega$ gives $E=(2)$ and leaves the list $(1,5)$.
Thus $\mathcal{G}(\omega)=(3,(1))$. Adjoining one more $1$ gives $\lambda=(1^2)$, and adding $(3,1)$ to $(2,2)$ gives back $(5,3)$.

In each of the next six bijections, we have $b=2$ and $1\notin\lambda$.
We take $j=4$. Since $2^2-T_4=-6$, it follows from \eqref{eq-weight-difference} that
\begin{equation}\label{eq-weight-shift}
 |\nu|=|\lambda|-3.
\end{equation}
Moreover, in view of Lemma~\ref{lem-bijection-5}, we require $m_1(\nu)\le2$.
We first consider the cases in which $\lambda$ contains a $3$ or a $4$.

\begin{lemma}\label{lem-bijection-7}
There is a bijection $\phi_{7}$ between $\mathcal{A}_{7}(n)$ and $\mathcal{B}_{7}(n)$.
\end{lemma}
\begin{proof}
Given $\pi\in\mathcal{A}_7(n)$, we have $\mathcal{F}(\pi)=(2,\lambda)$, where $1\notin\lambda$ and $3\in\lambda$.
Deleting one copy of $3$ from $\lambda$ gives a partition $\nu$ satisfying \eqref{eq-weight-shift}.
We define
\[
 f_7(2,\lambda)=\bigl(4,\lambda\setminus(3)\bigr).
\]
Since $m_1(\nu)=m_1(\lambda)=0$, we obtain $\phi_7(\pi)\in\mathcal{B}_7(n)$.

Conversely, given $\omega\in\mathcal{B}_7(n)$, Lemma~\ref{lem-triangular} gives $\mathcal{G}(\omega)=(4,\nu)$ with $1\notin\nu$.
We recover $b=2$ and form $\lambda$ by adjoining a single $3$ to $\nu$. That is,
\[
 f_7^{-1}(4,\nu)=\bigl(2,\nu\cup(3)\bigr).
\]
Then $1\notin\lambda$ and $3\in\lambda$, as required.
The two constructions change the multiplicity of $3$ by exactly one in opposite directions and leave all other multiplicities unchanged.
Hence they are mutually inverse.
\end{proof}

The partition $\nu$ may be empty. For example, if $\pi=(9,1)\in\mathcal{A}_7(10)$, then $(9,1)-(3,1)=(6,0)$ and Lemma~\ref{lem-square} gives $(b,\lambda)=(2,(3))$.
The map $f_7$ deletes the sole part $3$ and sets the index to $4$, giving $(j,\nu)=(4,\varnothing)$.
Both $\rho$ and $E$ are therefore empty. Since $j=4$ gives $(u,v)=(0,2)$, the construction in Lemma~\ref{lem-triangular} reduces to restoring the staircase $(3,7)$, so $\omega=\phi_7(\pi)=(7,3)\in\mathcal{B}_7(10)$.
Starting with $(7,3)$, we have $d=-2$ and $\beta=\varnothing$, so $\mathcal{G}((7,3))=(4,\varnothing)$.
Adjoining a $3$ gives $(b,\lambda)=(2,(3))$.
Taking $\lambda_2=0$ in \eqref{eq-square-inverse}, we obtain $(2\cdot3+3,2\cdot0+1)=(9,1)$.

\begin{lemma}\label{lem-bijection-8}
There is a bijection $\phi_{8}$ between $\mathcal{A}_{8}(n)$ and $\mathcal{B}_{8}(n)$.
\end{lemma}
\begin{proof}
Suppose that $\pi\in\mathcal{A}_8(n)$ and $\mathcal{F}(\pi)=(2,\lambda)$.
Then $\lambda$ contains a $4$ but contains neither a $1$ nor a $3$.
We replace one copy of $4$ by a $1$ and define
\[
 f_8(2,\lambda)=\bigl(4,(\lambda\setminus(4))\cup(1)\bigr).
\]
Clearly, $|\nu|=|\lambda|-4+1=|\lambda|-3$.
Moreover, $m_1(\nu)=1$ and $3\notin\nu$, so $\phi_8(\pi)\in\mathcal{B}_8(n)$.

Conversely, let $\omega\in\mathcal{B}_8(n)$ and $\mathcal{G}(\omega)=(4,\nu)$.
Since $\nu$ contains exactly one $1$, replacing this $1$ by a $4$ gives a partition $\lambda$ with no ones.
We set
\[
 f_8^{-1}(4,\nu)=\bigl(2,(\nu\setminus(1))\cup(4)\bigr).
\]
The condition $3\notin\nu$ ensures that $3\notin\lambda$.
Thus $\mathcal{F}^{-1}(2,\lambda)$ belongs to $\mathcal{A}_8(n)$.
Replacing a $4$ in $\lambda$ by a $1$ recovers $\nu$, irrespective of the number of copies of $4$ in $\lambda$.
This completes the proof.
\end{proof}

If we increase the larger part of $(9,1)$ by $2$, we obtain $\pi=(11,1)\in\mathcal{A}_8(12)$.
Since $(11,1)-(3,1)=(8,0)$, Lemma~\ref{lem-square} gives $(b,\lambda)=(2,(4))$.
The map $f_8$ replaces $4$ by $1$ and sets $j=4$, yielding $(j,\nu)=(4,(1))$.
As $\rho=\varnothing$ and $d=-2$, the two parts obtained from the staircase in Lemma~\ref{lem-triangular} are again $3$ and $7$.
The unpaired $1$ accounts for $E=(2)$ and hence for the two additional ones in $\omega=\phi_8(\pi)=(7,3,1^2)\in\mathcal{B}_8(12)$.
In the reverse direction, combining the two ones in $\omega$ gives $E=(2)$.
Hence $\nu=E/2=(1)$, and $f_8^{-1}$ replaces this $1$ by a $4$.
With $b=2$, we recover $\pi=(2\cdot4+3,1)=(11,1)$.

For $9\le i\le12$ and $\pi\in\mathcal{A}_i(n)$, we have $\mathcal{F}(\pi)=(2,\lambda)$, where $\lambda$ is of the form \eqref{eq-lambda}.
We use the notation in \eqref{eq-nu} for $\nu$.
In each case $t=k$, since the multiplicity of $2$ is unchanged.
When $\ell\ge3$, we shall adjoin two ones. In view of \eqref{eq-weight-shift}, we must therefore decrease the sum of $v_1,\ldots,v_\ell$ by $5$.

\begin{lemma}\label{lem-bijection-9}
There is a bijection $\phi_{9}$ between $\mathcal{A}_{9}(n)$ and $\mathcal{B}_{9}(n)$.
\end{lemma}
\begin{proof}
Given $\pi\in\mathcal{A}_9(n)$, we have $\lambda=(v_1,\ldots,v_\ell,2^k)$ with $\ell\ge3$ and $v_\ell\ge5$.
We first subtract $2$ from each of $v_1,\ldots,v_\ell$.
This decreases their sum by $2\ell$. We therefore add $2\ell-5$ to the first of the resulting parts and adjoin two ones.
That is, we define $f_9(2,\lambda)=(4,\nu)$, where
\[
 \nu=\bigl(v_1-2+(2\ell-5),v_2-2,\ldots,v_\ell-2,2^k,1^2\bigr).
\]
Since $v_\ell-2\ge3$ and $2\ell-5\ge1$, we have $h=\ell$ and $m=2$.
Moreover,
\begin{align*}
 x_1-x_2&=v_1-v_2+2\ell-5\ge2h-5,\\
 |\nu|-|\lambda|&=-2\ell+(2\ell-5)+2=-3.
\end{align*}
It follows that $\nu$ satisfies \eqref{eq-weight-shift} and $\mathcal{G}^{-1}(4,\nu)\in\mathcal{B}_9(n)$.

Conversely, given $\omega\in\mathcal{B}_9(n)$, let $\mathcal{G}(\omega)=(4,\nu)$.
Then $\nu=(x_1,\ldots,x_h,2^t,1^2)$, where $h\ge3$ and $x_1-x_2\ge2h-5$.
In particular, $x_1$ is the unique largest part of $\nu$.
We delete the two ones, subtract $2h-5$ from $x_1$ and add $2$ to each of the first $h$ parts.
Thus $f_9^{-1}(4,\nu)=(2,\lambda)$, where
\[
 \lambda=\bigl(x_1-(2h-5)+2,x_2+2,\ldots,x_h+2,2^t\bigr).
\]
Since
\[
 x_1-(2h-5)+2\ge x_2+2\ge\cdots\ge x_h+2\ge5,
\]
we deduce that $\lambda$ is a partition of the form \eqref{eq-lambda} with $\ell=h\ge3$.
Hence $\mathcal{F}^{-1}(2,\lambda)\in\mathcal{A}_9(n)$.
The equality $\ell=h$ shows that the amount subtracted from $x_1$ is precisely the amount added to $v_1-2$.
It follows that the two constructions are inverses of each other.
\end{proof}

An even part of $\pi$ may contribute to the list $v_1,\ldots,v_\ell$. To see this, take $\pi=(13,11,10)\in\mathcal{A}_9(34)$.
In Lemma~\ref{lem-square} we subtract $(3,1)$ from the two odd parts and leave the even part $10$ unchanged.
All three entries are now $10$, so halving gives $(b,\lambda)=(2,(5^3))$.
To compute $f_9$, we first subtract $2$ from each of the three fives. Since $\ell=3$, we add $2\ell-5=1$ to the first of the resulting threes and then adjoin two ones. Thus $(j,\nu)=(4,(4,3^2,1^2))$.
In Lemma~\ref{lem-triangular}, the two threes and the two ones give $\rho=(3,1)$, while the unpaired $4$ gives $E=(8)$.
Since $d=-2$, we start with $(u,v)=(0,2)$. We have $\rho_1=3\ge3$ and $\rho_2=1<4$, so $(u,v)=(1,3)$.
The first row of $\rho$ fills the rectangle, leaving one cell below it. Thus $\alpha=\varnothing$ and $\beta=(1)$.
The two lists are $(1)$ and $(3,7,15)$, since $11+4\beta_1=15$. Splitting $8$ into eight more ones gives
\[
 \omega=\mathcal{G}^{-1}(4,(4,3^2,1^2))=(15,7,3,1^9)\in\mathcal{B}_9(34).
\]
Conversely, $m_1(\omega)=9=8+1$ gives $E=(8)$ and leaves the lists $(1)$ and $(3,7,15)$.
We recover $\rho=(3,1)$ and hence $\nu=(4,3^2,1^2)$.
Here $h=3$ and $x_1-x_2=4-3=2h-5$. Deleting the two ones and subtracting $1$ from the largest part leaves $(3,3,3)$.
Adding $2$ to each part gives $\lambda=(5^3)$.
Finally, $b=2$ gives $\pi=(10+3,10+1,10)=(13,11,10)$.

\begin{lemma}\label{lem-bijection-10}
There is a bijection $\phi_{10}$ between $\mathcal{A}_{10}(n)$ and $\mathcal{B}_{10}(n)$.
\end{lemma}
\begin{proof}
Let $\pi\in\mathcal{A}_{10}(n)$ and $\mathcal{F}(\pi)=(2,\lambda)$.
In this case $\lambda=(v_1,v_2,2^k)$, where $v_1>v_2\ge5$.
We subtract $3$ from $v_1$ and $2$ from $v_2$, and then adjoin two ones.
More precisely, we define
\[
 f_{10}(2,\lambda)=\bigl(4,(v_1-3,v_2-2,2^k,1^2)\bigr).
\]
Since $v_1-v_2\ge1$, we have
\[
 v_1-3\ge v_2-2\ge3.
\]
Thus $\nu$ has exactly two parts greater than $2$ and exactly two ones.
Moreover, $|\nu|=|\lambda|-3-2+2=|\lambda|-3$.
Hence $\phi_{10}(\pi)\in\mathcal{B}_{10}(n)$.

Conversely, suppose that $\omega\in\mathcal{B}_{10}(n)$ and $\mathcal{G}(\omega)=(4,\nu)$.
Then $\nu=(x_1,x_2,2^t,1^2)$ with $x_1\ge x_2\ge3$.
We delete the two ones and add $3$ and $2$ to $x_1$ and $x_2$, respectively.
That is,
\[
 f_{10}^{-1}(4,\nu)=\bigl(2,(x_1+3,x_2+2,2^t)\bigr).
\]
Clearly, $x_1+3>x_2+2\ge5$, even when $x_1=x_2$.
Thus $\mathcal{F}^{-1}(2,\lambda)\in\mathcal{A}_{10}(n)$.
Since $v_1=x_1+3$ and $v_2=x_2+2$, the two constructions are mutually inverse.
\end{proof}

The equality $x_1=x_2$ occurs, for instance, when $\pi=(15,11)\in\mathcal{A}_{10}(26)$.
Subtracting $(3,1)$ leaves $(12,10)$, so $(b,\lambda)=(2,(6,5))$ by Lemma~\ref{lem-square}.
Although $6>5$, the two subtractions in $f_{10}$ give $6-3=5-2=3$. Adjoining two ones yields $(j,\nu)=(4,(3^2,1^2))$.
Every part of $\nu$ belongs to a pair, so $\rho=(3,1)$ as in the preceding example, whereas $E=\varnothing$.
With $j=4$, Lemma~\ref{lem-triangular} again gives $(u,v)=(1,3)$, $\alpha=\varnothing$ and $\beta=(1)$.
Thus $a_1=1$ and $(c_1,c_2,c_3)=(3,7,15)$.
There are no further parts to split, and $\omega=\phi_{10}(\pi)=(15,7,3,1)\in\mathcal{B}_{10}(26)$.
To see how the two distinct parts of $\lambda$ are recovered, observe that $\mathcal{G}(\omega)=(4,(3^2,1^2))$.
After deleting the two ones, we add $3$ and $2$ to the two threes, respectively.
This gives $\lambda=(6,5)$ and hence $\pi=(2\cdot6+3,2\cdot5+1)=(15,11)$.

\begin{lemma}\label{lem-bijection-11}
There is a bijection $\phi_{11}$ between $\mathcal{A}_{11}(n)$ and $\mathcal{B}_{11}(n)$.
\end{lemma}
\begin{proof}
Given $\pi\in\mathcal{A}_{11}(n)$, let $\mathcal{F}(\pi)=(2,\lambda)$.
The two largest parts of $\lambda$ are equal. Write $\lambda=(w,w,2^k)$, where $w\ge5$.
We replace the two copies of $w$ by the three parts $2w-7$, $3$ and $1$. Thus
\[
 f_{11}(2,\lambda)=\bigl(4,(2w-7,3,2^k,1)\bigr).
\]
Since $w\ge5$, the part $2w-7$ is odd and at least $3$.
It follows that $h=2$, $m=1$ and $x_2=3$. Moreover,
\[
 |\nu|=(2w-7)+3+2k+1=2w+2k-3=|\lambda|-3.
\]
We therefore obtain $\phi_{11}(\pi)\in\mathcal{B}_{11}(n)$.

Conversely, let $\omega\in\mathcal{B}_{11}(n)$ and $\mathcal{G}(\omega)=(4,\nu)$.
Then $\nu=(x_1,3,2^t,1)$, where $x_1$ is odd and $x_1\ge3$.
Since $x_1+7$ is even and at least $10$, the integer $w=(x_1+7)/2$ is at least $5$.
Replacing $x_1$, $3$ and $1$ by two copies of $w$, we obtain
\[
 f_{11}^{-1}(4,\nu)=\bigl(2,(w,w,2^t)\bigr).
\]
Thus $\mathcal{F}^{-1}(2,\lambda)\in\mathcal{A}_{11}(n)$.
In particular, if $x_1=3$, we use both copies of $3$ and obtain $w=5$.
Since $2w-7=x_1$, the two replacements are mutually inverse.
\end{proof}

To illustrate the case $w=5$, take $\pi=(13,11)\in\mathcal{A}_{11}(24)$. Subtracting $(3,1)$ leaves $(10,10)$, so Lemma~\ref{lem-square} gives $(b,\lambda)=(2,(5^2))$.
The part $2w-7$ in $f_{11}$ is itself $3$. Together with the prescribed parts $3$ and $1$, it gives $(j,\nu)=(4,(3^2,1))$.
Since $m_3(\nu)=2$ and $m_1(\nu)=1$, we obtain $\rho=(3)$ and $E=(2)$.
Since $d=-2$, $\rho_1=3$ and $\rho_2=0$, the $1\times3$ rectangle fills all of $\rho$, so $\alpha=\beta=\varnothing$. Thus the two staircases in Lemma~\ref{lem-triangular} are unchanged, contributing $(1)$ and $(3,7,11)$.
The part $2$ supplies two further ones, giving $\omega=\phi_{11}(\pi)=(11,7,3,1^3)\in\mathcal{B}_{11}(24)$.
Conversely, combining two of the three ones leaves the two staircases unchanged and gives $E=(2)$.
Thus $\mathcal{G}(\omega)=(4,(3^2,1))$. Since $x_1=3$, we find $w=(3+7)/2=5$.
The two copies of $5$ in $\lambda$ give the odd parts $2\cdot5+3=13$ and $2\cdot5+1=11$ of $\pi$.

\begin{lemma}\label{lem-bijection-12}
There is a bijection $\phi_{12}$ between $\mathcal{A}_{12}(n)$ and $\mathcal{B}_{12}(n)$.
\end{lemma}
\begin{proof}
Let $\pi\in\mathcal{A}_{12}(n)$ and $\mathcal{F}(\pi)=(2,\lambda)$, where $\lambda=(w,2^k)$ with $w\ge8$.
We subtract $5$ from $w$ and adjoin two ones. That is,
\[
 f_{12}(2,\lambda)=\bigl(4,(w-5,2^k,1^2)\bigr).
\]
The condition $w\ge8$ ensures that $w-5\ge3$.
Hence $\nu$ has exactly one part greater than $2$ and exactly two ones.
Since $|\nu|=|\lambda|-5+2=|\lambda|-3$, we deduce that $\phi_{12}(\pi)\in\mathcal{B}_{12}(n)$.

Conversely, given $\omega\in\mathcal{B}_{12}(n)$, we have $\mathcal{G}(\omega)=(4,\nu)$, where $\nu=(x_1,2^t,1^2)$ and $x_1\ge3$.
We delete the two ones and add $5$ to the unique part greater than $2$.
Thus
\[
 f_{12}^{-1}(4,\nu)=\bigl(2,(x_1+5,2^t)\bigr).
\]
Since $x_1+5\ge8$, the resulting pair gives a partition in $\mathcal{A}_{12}(n)$.
We have recovered both $w=x_1+5$ and $k=t$ uniquely. Applying $f_{12}$ to this pair gives back $(4,\nu)$.
This completes the proof.
\end{proof}

Finally, take $\pi=(19,1)\in\mathcal{A}_{12}(20)$.
Since $(19,1)-(3,1)=(16,0)$, we get $(b,\lambda)=(2,(8))$ from Lemma~\ref{lem-square}.
The rule for $f_{12}$ reduces $8$ to $8-5=3$ and adjoins two ones, so $(j,\nu)=(4,(3,1^2))$.
Here the two ones form a pair and the $3$ is unpaired. Hence $\rho=(1)$ and $E=(6)$ in Lemma~\ref{lem-triangular}.
Since $j=4$ and $\rho_1=1<3$, we have $(u,v)=(0,2)$ and $\beta=\rho'=(1)$, so the staircase $(3,7)$ gives $3$ and $7+4=11$.
The other two copies of $3$ come from splitting $6$. Thus $\omega=\phi_{12}(\pi)=(11,3^3)\in\mathcal{B}_{12}(20)$.
In recovering $\pi$, two of the three copies of $3$ combine to form the part $6$ of $E$. The remaining parts $3$ and $11$ give $\beta=(1)$, so $\nu=(3,1^2)$.
We delete the two ones and add $5$ to $3$, obtaining $(b,\lambda)=(2,(8))$.
Equation \eqref{eq-square-inverse} now gives $(2\cdot8+3,1)=(19,1)$.

\begin{example}\label{exa-mixed}
We conclude this section by illustrating both $\phi_1$ and $\phi_1^{-1}$ for a partition having parts of both parities.
Let
\[
 \pi=(23,21,19,17,15,11,9,7,4^2,2^3)\in\mathcal{A}_1(136).
\]
Since $\pi$ has eight odd parts, we subtract $\delta_8$ from the first eight parts of $\pi$.
This gives
\[
 (23,21,19,17,15,11,9,7)-(15,13,11,9,7,5,3,1)=(8,8,8,8,8,6,6,6).
\]
We divide these eight entries and the five even parts of $\pi$ by $2$.
Thus, by Lemma~\ref{lem-square},
\[
 \mathcal{F}(\pi)=\bigl(8,(4^5,3^3,2^2,1^3)\bigr).
\]
Since $r=2$, we have $e_1=14$. Adjoining fourteen ones to $\lambda$, we obtain
\[
 (j,\nu)=f_1(8,\lambda)=\bigl(8,(4^5,3^3,2^2,1^{17})\bigr).
\]

We now apply Lemma~\ref{lem-triangular} to determine $\mathcal{G}^{-1}(j,\nu)$.
Since the multiplicities of $4$, $3$, $2$ and $1$ in $\nu$ are $5$, $3$, $2$ and $17$, respectively, we have
\[
 (q_4,q_3,q_2,q_1)=(2,1,1,8),\qquad
 (\epsilon_4,\epsilon_3,\epsilon_2,\epsilon_1)=(1,1,0,1).
\]
It follows that $\rho=(4^2,3,2,1^8)$ and $E=(8,6,2)$.
Now $d=-j/2=-4$. Since $\rho_1=4<5$, we have $(u,v)=(0,4)$.
Hence $\alpha=\varnothing$ and $\beta=\rho'=(12,4,3,2)$.
Restoring the second staircase in \eqref{eq-staircases} gives
\[
 4(2,3,4,12)+(3,7,11,15)=(11,19,27,63).
\]
Splitting $8$ and $2$ gives eight ones and two ones, respectively, and splitting $6$ gives two threes.
Thus
\[
 \omega=\phi_1(\pi)=(63,27,19,11,3^2,1^{10})\in\mathcal{B}_1(136).
\]

Conversely, given $\omega=(63,27,19,11,3^2,1^{10})$, we write $m_1(\omega)=10=8+2$ and $m_3(\omega)=2$.
By Glaisher's bijection, the ten ones give the parts $8$ and $2$, and the two threes give the part $6$.
Thus $E=(8,6,2)$. The remaining four parts are all congruent to $3$ modulo $4$, so $u=0$, $v=4$ and $j=8$.
Since
\[
 \tfrac14\bigl((11,19,27,63)-(3,7,11,15)\bigr)=(2,3,4,12),
\]
we obtain $\beta=(12,4,3,2)$ and $\rho=\beta'=(4^2,3,2,1^8)$.
By \eqref{eq-triangular-map}, we have
\[
 \nu=\rho\cup\rho\cup(4,3,1)=(4^5,3^3,2^2,1^{17}).
\]
Now $r=j/4=2$, so $f_1^{-1}$ gives $b=8$ and deletes fourteen of the seventeen ones.
Consequently, $\lambda=(4^5,3^3,2^2,1^3)$.
Doubling the parts of $\lambda$ and adding $\delta_8$ to the first eight entries, we recover
\[
 \phi_1^{-1}(\omega)=(23,21,19,17,15,11,9,7,4^2,2^3)=\pi.
\]
\end{example}

\section{\texorpdfstring{The remaining subsets and the proof of the\\main theorem}{The remaining subsets and the proof of the main theorem}}\label{sec-remaining-subsets}
In view of the twelve bijections established in Section~\ref{sec-bijections}, it remains to compare $\mathcal{A}_0(n)$ and $\mathcal{B}_0(n)$.
By Lemmas~\ref{lem-bijection-1}--\ref{lem-bijection-12}, we have
\[
 |\mathcal{A}_i(n)|=|\mathcal{B}_i(n)|\qquad (1\le i\le12).
\]
It follows from \eqref{eq-decomposition-a} and \eqref{eq-decomposition-b} that
\begin{equation}\label{eq-count-difference}
 p_{ed}^{ou}(n)-p_{eu}^{od}(n)=|\mathcal{B}_0(n)|-|\mathcal{A}_0(n)|.
\end{equation}

We first determine the number of partitions in $\mathcal{A}_0(n)$.
Given $\pi\in\mathcal{A}_0(n)$, let $\mathcal{F}(\pi)=(2,\lambda)$.
By \eqref{eq-square-weight}, we have $n=4+2|\lambda|$.
Substituting the four forms of $\lambda$ in \eqref{eq-exceptional-partitions}, we obtain
\[
 n=\begin{cases}
  4+4k,  & \lambda=(2^k),\\
  14+4k, & \lambda=(5,2^k),\\
  16+4k, & \lambda=(6,2^k),\\
  18+4k, & \lambda=(7,2^k),
 \end{cases}
\]
where $k$ is a nonnegative integer.
Conversely, for each $a\in\{4,14,16,18\}$ such that $n-a$ is a nonnegative multiple of $4$, we have $k=(n-a)/4$.
The corresponding partition $\lambda$ is therefore uniquely determined, and so is $\pi$ by Lemma~\ref{lem-square}.
Since $4$ and $16$ are congruent to $0$ modulo $4$, whereas $14$ and $18$ are congruent to $2$ modulo $4$, we deduce that
\begin{equation}\label{eq-remainder-count}
 |\mathcal{A}_0(n)|=|\{a\in\{4,14,16,18\}\mid n-a\in4\mathbb{Z}_{\ge0}\}|\le2.
\end{equation}

Before proving Theorem~\ref{thm-main}, we give the following consequence of the twelve bijections.

\begin{corollary}\label{cor-odd-bound}
Let $o(n)=|\mathcal{O}(n)|$. For every positive integer $n$,
\[
 p_{eu}^{od}(n)\le o(n)+2.
\]
Equality holds if and only if $n\in\{16,20,24\}$.
\end{corollary}
\begin{proof}
Recall that $\mathcal{B}_i(n)\subseteq\mathcal{O}(n)$ for $1\le i\le12$.
It follows from \eqref{eq-decomposition-b} that
\[
 o(n)=|\mathcal{B}_0(n)\cap\mathcal{O}(n)|+\sum_{i=1}^{12}|\mathcal{B}_i(n)|.
\]
Consequently, by \eqref{eq-decomposition-a} and \eqref{eq-remainder-count}, we have
\[
 p_{eu}^{od}(n)-o(n)=|\mathcal{A}_0(n)|-|\mathcal{B}_0(n)\cap\mathcal{O}(n)|\le2.
\]
It follows that $p_{eu}^{od}(n)=o(n)+2$ if and only if $|\mathcal{A}_0(n)|=2$ and $\mathcal{B}_0(n)\cap\mathcal{O}(n)=\varnothing$.

Suppose that $|\mathcal{A}_0(n)|=2$.
By \eqref{eq-remainder-count}, either $n\equiv2\pmod4$ and $n\ge18$, or $n\equiv0\pmod4$ and $n\ge16$.
We first consider the case $n\equiv2\pmod4$.
Let $k=(n-14)/4$ and $\nu=(2^k,1^2)$. Since
\[
 T_4+2|\nu|=10+2(2k+2)=n,
\]
Lemma~\ref{lem-triangular} gives a partition $\omega=\mathcal{G}^{-1}(4,\nu)\in\mathcal{O}(n)$.
Here $j=4$, $m=2$ and $h=0$ in the notation of \eqref{eq-nu}.
Hence $\omega$ belongs to none of the subsets $\mathcal{B}_i(n)$ for $1\le i\le12$, and so $\omega\in\mathcal{B}_0(n)$.

Now suppose that $n\equiv0\pmod4$ and $n\ge28$.
Taking $k=(n-28)/4$ and $\nu=(2^k)$, we have $T_7+2|\nu|=28+4k=n$.
Thus $\omega=\mathcal{G}^{-1}(7,\nu)\in\mathcal{O}(n)$.
Since $j=7$, the only one of the twelve subsets that can contain $\omega$ is $\mathcal{B}_3(n)$.
However, for $r=1$ the definition of $\mathcal{B}_3(n)$ requires $m\ge4r^2+r-1=4$, while $m=0$.
Hence $\omega\in\mathcal{B}_0(n)\cap\mathcal{O}(n)$.

It remains to show that
\[
 \mathcal{B}_0(n)\cap\mathcal{O}(n)=\varnothing\qquad\text{for }n=16,20,24.
\]
Let $n\in\{16,20,24\}$. Given $\omega\in\mathcal{O}(n)$, let $\mathcal{G}(\omega)=(j,\nu)$.
Since $T_j$ is even and $T_j\le n<T_7=28$, we have $j=0$, $3$ or $4$.
If $j=0$ or $j=3$, then $\omega$ belongs to $\mathcal{B}_1(n)$ or $\mathcal{B}_6(n)$, respectively.

Suppose that $j=4$. Then
\[
 |\nu|=\frac{n-10}{2}\in\{3,5,7\}.
\]
Let $m=m_1(\nu)$. If $m\ge3$ or $m=0$, then $\omega$ belongs to $\mathcal{B}_5(n)$ or $\mathcal{B}_7(n)$, respectively.

Suppose that $m=1$. If $3\notin\nu$, then $\omega\in\mathcal{B}_8(n)$.
Otherwise, we delete a $3$ and the unique $1$ from $\nu$. The remaining partition has odd weight at most $3$ and contains no ones.
The only such partition is $(3)$. Thus $\nu=(3^2,1)$ and $\omega\in\mathcal{B}_{11}(n)$.

Finally, suppose that $m=2$. Deleting the two ones leaves a partition of odd weight at most $5$ with no ones.
At least one of its parts is odd and hence at least $3$.
Since two parts greater than $2$ would have sum at least $6$, we have $h=1$.
It follows that $\omega\in\mathcal{B}_{12}(n)$.
Thus every partition in $\mathcal{O}(n)$ belongs to one of the twelve subsets.
Since $|\mathcal{A}_0(n)|=2$ for $n=16,20,24$, the proof is complete.
\end{proof}

\begin{proof}[Proof of Theorem~\ref{thm-main}]
In view of \eqref{eq-count-difference}, it suffices to construct an injection $\psi$ from $\mathcal{A}_0(n)$ to $\mathcal{B}_0(n)$ and to determine when $\psi$ is surjective.

Given $\pi\in\mathcal{A}_0(n)$, let $\mathcal{F}(\pi)=(2,\lambda)$.
By \eqref{eq-exceptional-partitions}, we may define
\[
 \psi(\pi)=
 \begin{cases}
  (n), & \text{if $\lambda=(2^k)$ or $(5,2^k)$},\\
  (n-2,2), & \text{if $\lambda=(6,2^k)$ or $(7,2^k)$}.
 \end{cases}
\]
Since $n=4+2|\lambda|$, the integer $n$ is even.
Moreover, in the second case we have $n\ge16$, so that $n-2>2$.
Thus $\psi(\pi)$ is a partition of $n$ into distinct even parts.
Since every partition in $\mathcal{B}_i(n)$ for $1\le i\le12$ has only odd parts, we deduce that $\psi(\pi)\in\mathcal{B}_0(n)$.

Conversely, given $\omega$ in the image of $\psi$, we have $n-4k\in\{4,14\}$ if $\omega=(n)$ and $n-4k\in\{16,18\}$ if $\omega=(n-2,2)$.
In either case, the two possible values are incongruent modulo $4$.
Thus we recover $\lambda$ as follows.
\[
 \lambda=
 \begin{cases}
  (2^{(n-4)/4}), & \omega=(n),\quad n\equiv0\pmod4,\\
  (5,2^{(n-14)/4}), & \omega=(n),\quad n\equiv2\pmod4,\\
  (6,2^{(n-16)/4}), & \omega=(n-2,2),\quad n\equiv0\pmod4,\\
  (7,2^{(n-18)/4}), & \omega=(n-2,2),\quad n\equiv2\pmod4.
 \end{cases}
\]
Since $b=2$, it follows from \eqref{eq-square-inverse} that
\[
 \psi^{-1}(\omega)=\mathcal{F}^{-1}(2,\lambda)
 =(2\lambda_1+3,2\lambda_2+1,2\lambda_3,2\lambda_4,\ldots),
\]
where we delete all zero parts.
Thus $\pi$ is uniquely determined by $\omega$, which proves that $\psi$ is injective.

For instance, take $(7,5,4)$ and $(15,1)$ in $\mathcal{A}_0(16)$.
Subtracting $(3,1)$ from the first two parts of each partition and dividing all entries by $2$ as in Lemma~\ref{lem-square}, we obtain
\[
 \mathcal{F}((7,5,4))=(2,(2^3))\qquad\text{and}\qquad
 \mathcal{F}((15,1))=(2,(6)).
\]
Hence $\psi((7,5,4))=(16)$ and $\psi((15,1))=(14,2)$.
Since $16\equiv0\pmod4$, the images $(16)$ and $(14,2)$ give $\lambda=(2^3)$ and $\lambda=(6)$, respectively.
We thus recover $(4+3,4+1,4)=(7,5,4)$ and $(12+3,1)=(15,1)$.

For $n=18$, subtracting $(3,1)$ from $(13,5)$ and $(17,1)$ gives $(10,4)$ and $(14,0)$, respectively.
Thus $\mathcal{F}((13,5))=(2,(5,2))$ and $\mathcal{F}((17,1))=(2,(7))$, so that
\[
 \psi((13,5))=(18)\qquad\text{and}\qquad \psi((17,1))=(16,2).
\]
This time $18\equiv2\pmod4$. Hence $(18)$ gives $k=(18-14)/4=1$ and $\lambda=(5,2)$, whereas $(16,2)$ gives $k=(18-18)/4=0$ and $\lambda=(7)$.
By \eqref{eq-square-inverse}, the corresponding preimages are $(10+3,4+1)=(13,5)$ and $(14+3,1)=(17,1)$.

Combining $\psi$ with the twelve bijections in Section~\ref{sec-bijections}, we obtain an injection $\Phi$ from $\mathcal{A}(n)$ to $\mathcal{B}(n)$ given by
\[
 \Phi(\pi)=
 \begin{cases}
  \psi(\pi), & \pi\in\mathcal{A}_0(n),\\
  \phi_i(\pi), & \pi\in\mathcal{A}_i(n),\quad 1\le i\le12.
 \end{cases}
\]
Indeed, the images of these thirteen maps are pairwise disjoint by \eqref{eq-decomposition-b}.
This proves \eqref{eq-main-inequality}.

It remains to determine when equality holds.
Since $\phi_i$ maps $\mathcal{A}_i(n)$ onto $\mathcal{B}_i(n)$ for $1\le i\le12$, the set of partitions in $\mathcal{B}(n)$ which are not in the image of $\Phi$ is
\[
 \mathcal{U}(n)=\mathcal{B}_0(n)\setminus\psi(\mathcal{A}_0(n)).
\]
Hence $p_{ed}^{ou}(n)-p_{eu}^{od}(n)=|\mathcal{U}(n)|$.

For $n\ge5$, let
\begin{equation}\label{eq-unmatched-partition}
 \eta_n=\begin{cases}
  (n-2,2),& n\text{ odd},\\
  (n-2,2),& n=6,8,\\
  (n-4,4),& n\ge10\text{ even}.
 \end{cases}
\end{equation}
If $n$ is odd, then $n-2$ is odd and $n-2>2$.
Thus $\eta_n$ has both an odd part and an even part, whereas every part of $\psi(\pi)$ is even.
If $n=6$ or $8$, then $\eta_n$ has two distinct even parts, while a partition of the form $(n-2,2)$ can occur in the image of $\psi$ only when $n\ge16$.
For even $n\ge10$, we have $n-4>4$, so the two even parts of $\eta_n$ are distinct and the smaller part is $4$.
Every two-part partition in the image of $\psi$ has smaller part $2$.
It follows that in all three cases $\eta_n\in\mathcal{B}_0(n)$ and $\eta_n\notin\psi(\mathcal{A}_0(n))$.
Hence $\mathcal{U}(n)\ne\varnothing$ for $n\ge5$.

For $n=2,3$, we have $\mathcal{A}(n)=\{(n)\}$ and $\mathcal{B}(n)=\{(n),(1^n)\}$.
By Lemma~\ref{lem-square}, $\mathcal{F}((2))=(0,(1))$ and $\mathcal{F}((3))=(1,(1))$.
Since $r=0$ in both cases, $f_1$ and $f_2$ leave the respective pairs unchanged.
It follows from Lemma~\ref{lem-triangular} that $\Phi((2))=(1^2)$ and $\Phi((3))=(1^3)$.
Hence $\mathcal{U}(2)=\{(2)\}$ and $\mathcal{U}(3)=\{(3)\}$.

Finally, $\mathcal{A}(1)=\mathcal{B}(1)=\{(1)\}$, and for $n=4$, we have
\[
 \mathcal{A}(4)=\{(4),(3,1),(2^2)\}\qquad\text{and}\qquad
 \mathcal{B}(4)=\{(4),(3,1),(1^4)\}.
\]
Thus equality in \eqref{eq-main-inequality} holds if and only if $n=1$ or $4$.
This completes the proof.
\end{proof}

\section{Concluding remarks}\label{sec-concluding}
We have proved that $p_{eu}^{od}(n)\le p_{ed}^{ou}(n)$ for all $n$, with equality only for $n=1$ and $4$, by dividing $\mathcal{A}(n)$ and $\mathcal{B}(n)$ into thirteen subsets, matching twelve pairs by explicit bijections and treating the remaining pair directly; this also yields $p_{eu}^{od}(n)\le o(n)+2$.
Of the three inequalities left open by Ballantine and Welch~\cite[Section~5]{Ballantine2025Combinatorial}, Fan and Xia~\cite{Fan2026A} settled the first for $n\ge50$ and Theorem~\ref{thm-main} the second; the third, $p^{ou}_{eu}(n)<p^{ed}_{ou}(n)$ in the notation of~\cite{Ballantine2025Combinatorial}, still lacks a combinatorial proof.

\section{Declarations}
\subsection{Conflict of interest statement} On behalf of all authors, the corresponding author states that there is no conflict of interest.

\subsection{Data availability} No data was used for the research described in the article.

\subsection{Funding statement} The second author was supported by the Doctoral Elite Cultivation Program of the School of Mathematics and Statistics, Northwestern Polytechnical University (Grant No. 202603).

\subsection{Ethics declaration} Not applicable.


\section*{Declaration of AI-assisted technologies}
During the preparation of this work the authors used ChatGPT to improve the language, correct grammatical errors and check the proofs. After using this tool, the authors reviewed and edited the content as needed and take full responsibility for the content of the published article.


\end{document}